\documentclass[12pt,reqno]{amsart}
\usepackage{amssymb}
\usepackage{amsfonts}
\usepackage{tikz}
\usepackage[all]{xy}
\usepackage{hyperref}
\hypersetup{colorlinks=true,linkcolor=black,anchorcolor=black,citecolor=black}
\theoremstyle{plain}
\newtheorem{prop}{Proposition}
\newtheorem{theo}[prop]{Theorem}

\newtheorem{lemm}[prop]{Lemma}
\newtheorem{conj}[prop]{Conjecture}

\theoremstyle{definition}
\newtheorem{rema}[prop]{Remark}

\numberwithin{equation}{section}

\newcommand{\bG}{\mathbb G}
\newcommand{\bR}{\mathbb R}
\newcommand{\bZ}{\mathbb Z}
\DeclareMathOperator{\Cone}{Cone}
\DeclareMathOperator{\Hom}{Hom}
\DeclareMathOperator{\rank}{rank}

\newcommand{\R}{\mathbb R}

\newcommand{\RR}{\mathbb{R}}
\newcommand{\spanR}{\operatorname{span}_{\RR}}
\newcommand{\bP}{\mathbf{P}}

\newcommand{\Pp}{\bP_{s,\mathrm{prim}}}
\newcommand{\cT}{\mathcal{T}}
\usepackage{xcolor}

\title[Oda's conjecture in dimension 3]{Oda's conjecture in dimension 3}

\author[Yuri Tschinkel]{Yuri Tschinkel}
\address{
  Courant Institute,
  251 Mercer Street,
  New York, NY 10012, USA}
\address{Simons Foundation\\
160 Fifth Avenue\\
New York, NY 10010\\
USA}
\email{tschinkel@cims.nyu.edu}

\author[Zhijia Zhang]{Zhijia Zhang}

\address{
Department of Mathematics, Columbia University, New York, NY 10027, USA
}

\email{zhang.zhijia@columbia.edu}

\date{\today}

\begin{document}

\begin{abstract}
We prove Oda's strong factorization conjecture in dimension three.
Combined with toroidalization, it gives strong factorization for
birational maps of smooth projective threefolds over algebraically
closed fields of characteristic zero.
\end{abstract}

\maketitle

\section{Introduction}
\label{sect:intro}

Given a birational map 
$$
\phi:X\dashrightarrow Y
$$ 
of smooth projective algebraic varieties, over an algebraically closed field of characteristic zero, {\em strong factorization} asks for a common smooth model, obtained from each side by blowups with smooth centers. In contrast, {\em weak factorization}, established in \cite{AKMW},
allows a chain of blowups and blowdowns. 
The toric version of strong factorization is due to Oda
\cite{oda-1978}; see also \cite{da-silva-karu} for its fan
formulation. 
Adiprasito and Pak proved the {\em weighted} version of strong factorization, in all dimensions \cite{adiprasito-pak}; to the best of our knowledge, Oda's strong factorization conjecture is still open. Special cases of the conjecture have been proved in \cite{da-silva-karu}. Here, we prove Oda's strong factorization conjecture in dimension three.

We recall the combinatorial setup of toric geometry.
Let $N$ be a free $\bZ$-module of finite rank $d$ and put
\[
N_{\bR}=N\otimes_{\bZ}\bR,\qquad
M=\Hom(N,\bZ),\qquad M_{\bR}=M\otimes_{\bZ}\bR.
\]
Geometrically, $N$ is the lattice of cocharacters of the torus $\bG_m^d$.
For $e_1,\ldots,e_r\in N$, write
\[
\Cone(e_1,\ldots,e_r)
=\left\{\sum_{j=1}^r t_je_j:t_j\in\bR_{\geq0}\right\}.
\]
A cone is \emph{simplicial} if its primitive
ray generators are linearly independent, and \emph{smooth}
if those generators extend to a basis of $N$.

A \emph{fan} $\Sigma$ in $N$ is a finite collection of strictly convex rational polyhedral cones $\sigma\subset N_{\bR}$, closed
under taking {\em faces}, such that the intersection of any two cones in $\Sigma$ is a face of
each. We write
$$
|\Sigma|=\bigcup_{\sigma\in\Sigma}\sigma
$$
for the {\em support} of $\Sigma$.
A fan defines a \emph{toric variety} $X(\Sigma)$, 
i.e., an equivariant embedding of an algebraic torus, 
whose geometric properties reflect the combinatorial properties of the fan. E.g., $X(\Sigma)$ is smooth if and only if $\Sigma$ is smooth, i.e., all $\sigma\in \Sigma$ are smooth. 

A \emph{refinement}, or a \emph{subdivision}, of $\Sigma$ is a fan
with the same support whose cones are each contained in a cone of $\Sigma$.
A fan is a \emph{common refinement} of two fans if it refines both. 
The \emph{ordinary star subdivision} $\Sigma^*(\tau)$ of a smooth fan $\Sigma$ with
\emph{center} $\tau=\Cone(e_1,\ldots,e_r)\in\Sigma$ inserts the
ray with primitive generator $e=e_1+\cdots+e_r$;  each cone with
$\tau$ as a face is replaced by the cones obtained by substituting
$e$ for one of $e_1,\ldots,e_r$, together with their faces.
Note that $e$ is primitive and the resulting fan is smooth.

\begin{conj}[Oda]
    \label{conj:main}
Let $\Sigma_X$ and $\Sigma_Y$ be smooth fans with
$|\Sigma_X|=|\Sigma_Y|$. Then there is a fan $\Sigma_Z$ obtained
from each by a sequence of ordinary star subdivisions.
\end{conj}

An ordinary star subdivision corresponds to a toric blowup along
a smooth orbit closure. Geometrically, 
Oda's conjecture means that, given a torus-equivariant birational map 
$$
\phi:X\dashrightarrow Y
$$ 
of smooth projective toric varieties, there is a diagram:

\ 

\centerline{
\xymatrix{ 
& Z\ar[dl]_{\varphi} \ar[dr]^\psi&  \\
 X\ar@{-->}[rr]^{\phi}&  & Y  
}
}

\ 

\noindent
where $\varphi$ and $\psi$ are composites of torus-equivariant blow-ups along smooth orbit closures. 
This is easy to accomplish in dimension two.
Our main result is: 

\begin{theo}[Theorem~\ref{thm-fan}]\label{thm-mainoda}
Oda's conjecture holds in dimension 3.     
\end{theo}

This implies strong factorization for threefolds, via a well-understood path using 
Cutkosky's toroidalization theorems ~\cite[Corollary 1.5]{Cut-memoirs}, see also \cite[Section 6]{AKMW}, 
\cite{abramovichstrong,Matsukierra,cutkosky-toroidalization,cutkosky-strong}: 

\begin{theo}
\label{thm:main}
Let $\phi\colon X\dashrightarrow Y$ be a birational map between
smooth projective threefolds over an algebraically closed field of
characteristic zero. There is a smooth projective threefold $Z$
and a commutative diagram
\[
\xymatrix{
 & Z\ar[dl]_\varphi \ar[dr]^\psi & \\
 X\ar@{-->}[rr]^{\phi} & & Y
}
\]
in which $\varphi$ and $\psi$ are compositions of blowups with smooth
centers.
\end{theo}

\begin{rema}
It can be shown that if a finite group $G$ acts on $X$ and $Y$ and $\phi$
is $G$-equivariant, the centers can be chosen $G$-invariant at
every step.    
\end{rema}

The proof of Oda's conjecture in dimension three fixes a primitive vector $s\in N$, and bounds its coordinates in
the bases of the maximal cones in $\Sigma$. Sections~\ref{sec-preliminaries}
and~\ref{sect:synch} show how to \emph{adapt} both fans $\Sigma_X,\Sigma_Y$ to planes while
controlling this bound. Section~\ref{sec-top} makes the cones
attaining the bound common to the two fans. Induction on the
remaining cones then reduces the problem to bound one. In that case, projection along $s$ reduces
the problem to subdivisions of affine strips, see 
Section~\ref{sec-unit}.

Arguments similar to those in this note have appeared in, e.g.,  \cite{karulocal,Cutlocal}, which control the bound of coordinates of a fixed vector $s$ during subdivisions, \cite[Section 3.2]{adiprasito-pak} used the notion of {\em anchor}.
The paper \cite[Section 4]{deconcini}, \cite[Section 2]{Bakhtary} used the adaptation of fans to certain planes. 

\

\subsection*{Acknowledgments}
We shared a version of this paper with Karim Adiprasito, who kindly informed us about his results on this problem and his progress towards a higher-dimensional generalization.

\

\subsection*{AI disclosure} 
ChatGPT-6.2 Astra assisted in developing the combinatorial 
proofs. The paper was written by the authors, who are responsible for its correctness.
The authors used ChatGPT-6.2 Astra and Claude Fable 5.2 for improving the exposition and proofreading.

\section{Notions of toric geometry}
\label{sect:proof}

Let $N=\bZ^d$ and let $M$ be its dual.
We use the same letter for an integral linear form in $M$ and its
extension to $N_{\bR}$.
A nonzero lattice vector is \emph{primitive} if it is not a nontrivial integral multiple of another lattice vector.

Let $\Sigma$ be a fan in $N$, a finite
collection of {\em rational} cones in $N_{\bR}$; 
all cones considered here are \emph{strictly convex}: they contain no nonzero
linear subspace. 
A \emph{subfan} is a subset of $\Sigma$ that is a fan.
The dimension of a cone is the dimension of its real span;
the
\emph{relative interior} of a cone is its interior in its real span.
A vector in the support $|\Sigma|$ lies in the relative interior of a unique smallest cone, its \emph{carrier}.
Let
\[
\Sigma(j)=\{\sigma\in\Sigma:\dim(\sigma)=j\},
\]
be the set of $j$-dimensional cones of $\Sigma$.
A \emph{face} of a cone is its intersection with the zero set of a linear form
that is nonnegative on that cone.
A \emph{coface} of a cone $\sigma\in\Sigma(j)$ is
a $(j+1)$-dimensional cone containing $\sigma$.

We will refer to the following properties of a fan $\Sigma$:
\begin{itemize}
    \item  \emph{pure of dimension $d$} -- if every $\tau\in\Sigma$ is a face of a $\sigma\in \Sigma(d)$,
    \item \emph{complete}  -- if $|\Sigma|=N_{\bR}$,
    \item \emph{centrally symmetric} -- if for each $\sigma \in \Sigma$, one has $-\sigma\in \Sigma$, 
    \item \emph{smooth} -- if the primitive ray generators of each
    cone extend to a basis of $N$.
\end{itemize}
Let $\ell\in M$ be a nonzero element. A cone $\sigma$ is \emph{adapted}
to $\ell$ if $\ell$ does not change sign on it.
A fan $\Sigma$ is adapted to $\ell$ if every $\sigma\in \Sigma$ is adapted to $\ell$.
A $\tau=\Cone(e_1,e_2)\in \Sigma(2)$
is $\ell$-\emph{mixed} if
$\ell(e_1)\cdot \ell(e_2)<0$.
We let
$$
\Phi_{\ell}(\Sigma) \subseteq \Sigma(2)
$$
be the subset of $\ell$-mixed 2-dimensional cones in $\Sigma$.

We use a standard result about planar fans
\cite[Theorem 10.2.3 and Lemma 10.4.2]{toriccox}.

\begin{prop}\label{lem-plane}
Any finite set of rational rays in $N=\bZ^2$ is contained in a
complete centrally symmetric smooth fan. Every smooth subdivision
of a smooth $2$-dimensional cone $\Cone(e_1,e_2)$ is obtainable by
ordinary star subdivisions. In particular, any nontrivial such
subdivision contains the ray through $e_1+e_2$.
\end{prop}

\section{Ordinary star subdivisions with control}
\label{sec-preliminaries}

Throughout, $N\simeq \bZ^3$, $\Sigma$ is a
smooth fan in $N$, and $\ell\in M$ is primitive.

\subsection*{The anchor}
Fix a primitive vector $s\in N\setminus\{0\}$, called the \emph{anchor}.
If
$\sigma=\Cone(e_1,e_2,e_3)$ is smooth, there are unique $A_1,A_2,A_3\in \bZ$ such that
\begin{equation}\label{eq-star-coefficients}
s=A_1e_1+A_2e_2+A_3e_3.
\end{equation}
For a pure 3-dimensional smooth fan $\Sigma$ and $\sigma\in \Sigma(3)$, define {\em anchor heights}
\[
C_s(\sigma):=\max_{1\leq j\leq3}|A_j|,\qquad
C_s(\Sigma):=\max_{\sigma\in\Sigma(3)}C_s(\sigma).
\]
Fix an integer
$$
C\ge C_s(\Sigma).
$$

Let $e_1^\vee,e_2^\vee,e_3^\vee\in M$ be the dual basis, i.e.,
$e_j^\vee(e_j)=1$ and $e_j^\vee(e_k)=0$, for $j\neq k$. A \emph{primitive
normal} of a $\tau\in \Sigma(2)$ is a primitive $m_{\tau}\in M$ whose
kernel is the real span of $\tau$; there are exactly two, differing by sign.
The primitive normals of the face opposite $e_j$ in $\sigma$ are
$\pm e_j^\vee$. Thus for a pure $3$-dimensional fan,
$$
C_s(\Sigma)=\max_{\tau\in \Sigma(2)} |m_{\tau}(s)|.
$$
For $\tau=\Cone(e_1,e_2)$, define its \emph{anchor index} by
\[
i_s(\tau)=|\det(s,e_1,e_2)|.
\]
In a smooth coface $\sigma$ as in
\eqref{eq-star-coefficients}, it equals $|A_3|$; in particular,  it is independent of the choice of the coface.
When $i_s(\tau)=C$, the span of the face $\tau$
is called a \emph{top plane}.
The \emph{oriented top normal} of $\tau$ is a primitive normal $m_{\tau}$
with $m_{\tau}(s)=C$.

\subsection*{A 2-face star}
Star $\tau=\Cone(e_1,e_2)$ in a smooth
$\sigma=\Cone(e_1,e_2,e_3)$ and set $e_{12}=e_1+e_2$. The resulting 
\[
\sigma_1:=\Cone(e_{12},e_2,e_3),\qquad \sigma_2:=\Cone(e_1,e_{12},e_3)
\]
are smooth and 
\begin{equation}\label{eq-star-change}
\begin{split}
s&=A_1e_{12}+(A_2-A_1)e_2+A_3e_3,\\
s&=(A_1-A_2)e_1+A_2e_{12}+A_3e_3.
\end{split}
\end{equation}
If $|A_i|\leq C$ before the star, both $\sigma_1,\sigma_2$ satisfy the same
bound exactly when $|A_1-A_2|\leq C$.
The only new internal 2-face is $\tau'=\Cone(e_{12},e_3)$, with primitive normal $m_{\tau'}=e_1^\vee-e_2^\vee$, and $m_{\tau'}(s)=A_1-A_2$. All other new
2-faces subdivide the old ones. The inequality $|A_1-A_2|<C$ would prevent this ordinary star subdivision from creating a new
top plane in this coface.

\subsection*{Projections}
For $\tau=\Cone(e_1,e_2)\in\Phi_{\ell}(\Sigma)$,
put
\[
w_\ell(\tau):=|\ell(e_1)|+|\ell(e_2)|\geq2.
\]
Let
\[
\pi_s:N_{\bR}\longrightarrow N_{\bR}/\bR s
\]
be the quotient map. For $\tau=\Cone(e_1,e_2)\in \Phi_{\ell}(\Sigma)$
with $i_s(\tau)\neq 0$, and generators ordered so that $\ell(e_1)>0>\ell(e_2)$,
let
\begin{align}
    \label{eqn:lambda}
\Lambda_s(\tau):=\Cone(\pi_s(e_1),-\pi_s(e_2)).
\end{align}
The projected generators are linearly independent and form
a strongly convex 2-dimensional cone.

\begin{lemm}
\label{lem-companion}
Let $\tau=\Cone(e_1,e_2)$ be an $\ell$-mixed face of a smooth cone
$\sigma=\Cone(e_1,e_2,e_3)$, with the notation of
\eqref{eq-star-coefficients} and $\ell(e_1)>0>\ell(e_2)$.
Suppose $A_1\cdot A_2<0$, and $A_3\ell(e_3)$ has sign opposite to $A_1$. Then
another $\ell$-mixed face $\tau'$ of $\sigma$ has nonzero index $i_s(\tau')$
and $\Lambda_s(\tau')\subsetneq \Lambda_s(\tau)$.
\end{lemm}
\begin{proof}
Take $A_1>0>A_2$. If $A_3>0$, then $\ell(e_3)<0$ and
\begin{equation}
\label{eqn:mi}
-\pi_s(e_3)=\frac{A_1}{A_3}\pi_s(e_1)
             +\frac{-A_2}{A_3}(-\pi_s(e_2))
\end{equation}
lies strictly inside $\Lambda_s(\tau)$. Then we use the $\ell$-mixed face $\tau':=\Cone(e_1,e_3)$.
If $A_3<0$, then similarly, we use $\tau':=\Cone(e_2,e_3)$.
In both cases, we have $i_s(\tau')\neq 0$;
and the containment of $\Lambda_s(\tau')$ in $\Lambda_s(\tau)$ is proper, by \eqref{eqn:mi}.
The case when  $A_1<0<A_2$ is proved similarly.
\end{proof}

\subsection*{Control}

An ordinary star subdivision with center $\tau$ can
create additional $\ell$-mixed faces, and a new face $\tau'$ can have
$w_{\ell}(\tau')>w_{\ell}(\tau)$. We control this by an integer invariant attached
to each occurrence of a face in a fan.
For $\tau=\Cone(e_1,e_2)$ in a smooth
$\sigma=\Cone(e_1,e_2,e_3)$, with $A_3\neq0$, define 
\begin{equation}\label{eq-budget}
b_{\sigma,C}(\tau):=
\left\lfloor\frac{C+\operatorname{sgn}(A_3)A_1}{|A_3|}\right\rfloor
+\left\lfloor\frac{C+\operatorname{sgn}(A_3)A_2}{|A_3|}\right\rfloor,
\end{equation}
these are nonnegative integers since $C_s(\sigma)\le C$. 
Here $\operatorname{sgn}(x)$ is the sign of $x$, and $\lfloor x\rfloor$ is the greatest integer at most $x$.
For a smooth fan $\Sigma$, set
\[
U_{\Sigma,C}(\tau):=
\begin{cases}
\displaystyle\sum_{\substack{\sigma\in\Sigma(3),\\ \tau \subset\sigma}}
b_{\sigma,C}(\tau),&i_s(\tau)\neq0,\\
0,&i_s(\tau)=0.
\end{cases}
\]

\begin{lemm}
\label{lem-budget}
For an ordinary star subdivision $\Sigma^*=\Sigma^*(\tau)$ of $\Sigma$, with center $\tau\in \Sigma(2)$,
such that $C_s(\Sigma^*)\le C$,
and for every $\tau'\in \Sigma(2)\setminus \{\tau\}$, we have
\begin{equation}
    \label{eqn:str}
U_{\Sigma^*,C}(\tau') \le  U_{\Sigma,C}(\tau').
\end{equation}
If $i_s(\tau')\neq 0$ and one of the cofaces of $\tau'$ in $\Sigma$ changes then
the inequality in \eqref{eqn:str} is strict.
\end{lemm}

\begin{proof}
Only changing cofaces contribute to $U_{\Sigma,C}(\tau')-U_{\Sigma^*,C}(\tau')$.
For a cone $\tau'=\Cone(e_1,e_2)\in \Sigma(2)\setminus \{ \tau\}$, a changing  cone
$$
\sigma=\Cone(e_1,e_2,e_3)
$$ can only have
been starred at $\tau=\Cone(e_1,e_3)$ or $\tau=\Cone(e_2,e_3)$, and only one new 3-dimensional cone inside $\sigma$ contains $\tau'$.
The $s$-coordinates with respect to this cone are
\[
(A_1-A_3,A_2,A_3)\quad\text{or}\quad (A_1,A_2-A_3,A_3).
\]
Since $\operatorname{sgn}(A_3)A_3=|A_3|$, exactly one floor in
\eqref{eq-budget} decreases by one when $i_s(\tau')\ne 0$; the other is unchanged.
\end{proof}

\begin{lemm}\label{lem-births}
After ordinary star subdivision of $\Sigma$,
with center $\tau\in \Phi_{\ell}(\Sigma)$,
every new $\ell$-mixed face $\tau'$ satisfies one of the following
\begin{itemize}
    \item $w_\ell(\tau')<w_\ell(\tau)$, or
    \item $w_\ell(\tau')<w_\ell(\tau'')$, where $\tau''\in\Phi_\ell(\Sigma)$ and has a changed coface.
\end{itemize}
\end{lemm}
\begin{proof}
Write $\tau=\Cone(e_1,e_2)$, with $\ell(e_1)>0>\ell(e_2)$.
An ordinary star subdivision of $\Sigma$ in $\tau$ adds the following faces:
$$
\Cone(e_1,e_1+e_2),\quad \Cone(e_1+e_2,e_2),\quad \Cone(e_1+e_2,e_3),
$$
for every $e_3$ such that $\Cone(e_1,e_2,e_3)\in \Sigma$.
If $\ell(e_1+e_2)>0$, then $\Cone(e_1,e_1+e_2)$ is not $\ell$-mixed and  $\Cone(e_1+e_2,e_2)$ is $\ell$-mixed, and
$$
w_{\ell}(\Cone(e_1+e_2,e_2))=|\ell(e_1+e_2)|+|\ell(e_2)|=\ell(e_1)<w_\ell(\tau).
$$
For a new $\ell$-mixed face $\Cone(e_1+e_2,e_3)$, we know that $\ell(e_3)<0$ and
$$
w_\ell(\Cone(e_1+e_2,e_3))=\ell(e_1+e_2)-\ell(e_3)<\ell(e_1)-\ell(e_3)=w_\ell(\Cone(e_1,e_3)),
$$
where $\Cone(e_1,e_3)$ is an unchanged $\ell$-mixed face in a changed coface.

The case $\ell(e_1+e_2)<0$ is proved similarly. When $\ell(e_1+e_2)=0$, there is no new $\ell$-mixed face.
\end{proof}

\section{Adaptation to top normals when $C\ge 2$}
\label{sect:synch}

For two
input fans, a \emph{synchronized refinement} is a finite sequence of ordinary star subdivisions, choosing one center at
each step, performing ordinary star subdivision of this center in each current fan containing it, and doing nothing to a fan not containing it.

We first prove the theorem for pure fans; the reduction
to arbitrary fans is in Section~\ref{sec-unit}.
For the remainder of this section, $\Sigma_X,\Sigma_Y$ are pure
$3$-dimensional smooth fans with the same support. Fix an anchor
$s\in N$ and call
$$
C=C_s(\Sigma_X,\Sigma_Y):=\max(C_s(\Sigma_X),C_s(\Sigma_Y))
$$
the {\em cap} of $\Sigma_X$ and $\Sigma_Y$. For a primitive $\ell \in M$, put
$$
\Phi_{\ell}:= \Phi_{\ell}(\Sigma_X)\cup \Phi_\ell(\Sigma_Y) \subset \Sigma_X(2)\cup\Sigma_Y(2)
$$
for the set of $\ell$-mixed faces in either fan.

\begin{rema}
\label{rema:locality}
An ordinary star subdivision affects only subfans containing its
center; it restricts to the same ordinary star subdivision on all such subfans and to the identity on all others.
Synchronized refinements preserve identical subdivisions of every initially
common subfan.
\end{rema}

\subsection*{Inserting anchor rays}
A ray $\rho=\bR_{\ge 0}n$, for nonzero $n\in N$, is
\emph{supported} if $\rho\subseteq|\Sigma_X|\cap|\Sigma_Y|$.

\begin{lemm}
\label{lem-anchor}
Let $\rho_s=\bR_{\geq 0} s$ and $\rho_{-s} = \bR_{\geq 0} (-s)$. Then a finite synchronized
refinement of $\Sigma_X,\Sigma_Y$ inserts every supported ray in $\{\rho_s,\rho_{-s}\}$ without increasing the cap $C$.
\end{lemm}
\begin{proof}
Fix a sign $\varepsilon\in\{1,-1\}$ so that $\rho_{\varepsilon s}$ is supported and a fan in which the
carrier of $\varepsilon s$ has dimension $r>1$. If its generators
are $e_1,\ldots,e_r$, then $\varepsilon s=\sum_{j=1}^r a_je_j$, with
$1\leq a_j\leq C$, and all complementary coefficients vanish.
If $r=1$,
the ray $\rho_{\varepsilon s}$ is already in the chosen fan. Otherwise, perform 
a synchronized refinement with center the carrier of this ray. 
Since $a_j$ are positive integers and $a_j\leq C$, the anchor height of each new cone is $\leq C$. 

In any maximal cone containing the carrier, all remaining
anchor coordinates are zero. A new cone has one old coefficient and differences of old coefficients, hence all new absolute values are at most $C$.

Set $t=\min_j(a_j)$. In a new cone containing $\varepsilon s$ we have
\[
\varepsilon s=t(e_1+\cdots+e_r)+\sum_{j=1}^r(a_j-t)e_j.
\]
After zero terms are removed, this gives the new carrier, and
the sum of its coefficients is
$$
\sum_j a_j-(r-1)t<\sum_j a_j.
$$
If the center occurs in the second fan
then it is also the carrier there, since $\varepsilon s$ lies in its
relative interior. Thus the sum of the carrier coefficients over
both fans decreases. This inserts the ray in both fans in finitely
many steps. Repeat for the other supported sign. Ordinary stars
retain the rays already present.
\end{proof}

From now on, assume that both fans contain the supported signed anchor
rays. Adaptation to a form persists under further subdivisions.

\subsection*{Eligibility}
For $C\geq2$, let 
$$
\mathbf P_s=\mathbf P_{s}(C)\subset\{m\in M_{\bR}:m(s)=C\}
$$
be the convex hull of the 
current oriented top normals $m_{\tau}$, for faces 
$\tau\in \Sigma_X(2)\cup \Sigma_Y(2)$ with $i_s(\tau)= C\ge 2$.
Keep this polytope fixed throughout the adaptations. 
Let 
$$
\mathbf P_{s,\mathrm{prim}}\subset \mathbf P_{s}\cap M\subset \mathbf P_{s}
$$
be its finite set of \emph{primitive} lattice points. 

For a primitive $\ell\in M$ with $0\leq\ell(s)\leq C$, an
$\ell$-mixed face $\tau=\Cone(e_1,e_2)$ is \emph{eligible} if, in
every coface  $\Cone(e_1,e_2,e_3)$ in either fan, the following inequalities hold
for the anchor coefficients in \eqref{eq-star-coefficients}.
\begin{itemize}
\item If $\ell(s)<C$, then $|A_1-A_2|<C$.
\item If $\ell(s)=C$, then $|A_1-A_2|\leq C$, and in case of equality
the oriented normal
$\operatorname{sgn}(A_1-A_2)(e_1^\vee-e_2^\vee)$ belongs to
$\mathbf P_s$.
\end{itemize}
By \eqref{eq-star-change}, a star at an eligible face preserves
the cap and keeps all oriented top normals in $\mathbf P_s$.
If $\ell(s)<C$, it creates no new top plane. An existing top plane
persists because each old $2$-face survives or is subdivided in its
own plane.

\begin{lemm}\label{lemm:if}
Suppose $C\geq2$ and $\ell$ is primitive, with either
$\ell\in\mathbf P_{s,\mathrm{prim}}$ or $0\leq\ell(s)<C$.
\begin{enumerate}
    \item 
If $\Phi_\ell\ne\varnothing$, then some $\tau\in \Phi_{\ell}$ is eligible.
\item 
If $\tau \in \Phi_{\ell}$ is not eligible and $i_s(\tau)=0$ then  $$
w_{\ell}(\tau)=2\quad \text{ and } \quad \ell(s)=C.
$$
\end{enumerate}
\end{lemm}

\begin{proof}
We start by showing (2). 
Let $\tau=\Cone(e_1,e_2)\in \Phi_{\ell}$ be
a face that is not eligible with respect to $C$ and $\ell$, 
and with
$\ell(e_1)>0>\ell(e_2)$. Choose a coface $\sigma=\Cone(e_1,e_2,e_3)$ where eligibility
fails and write
$$
s=A_1e_1+A_2e_2+A_3e_3. 
$$
Since $\tau$ is not eligible, 
\begin{itemize}
    \item \(|A_1-A_2|\ge C\), and
    \item if \(\ell(s)=|A_1-A_2|=C\), the new
oriented top normal
\begin{align}
    \label{eqn:failure}
      m=\operatorname{sgn}(A_1-A_2)(e_1^\vee-e_2^\vee)\not\in \mathbf P_s.
\end{align}
\end{itemize}
Since \(|A_1-A_2|\ge C\), and $|A_1|,|A_2|\leq C$, we have \(A_1A_2\le 0\). Then
\begin{multline}
    \label{eqn:ineqells}
     |\ell(s)-A_3\ell(e_3)|= |A_1\ell(e_1)+A_2\ell(e_2)|\ge \\
     |A_1|+|A_2|=|A_1-A_2|\ge C.
\end{multline}
If $A_3=0$, primitivity of $s$ and $C\ge 2$ exclude $A_1A_2=0$, since otherwise $s=\pm Ce_i$.  
Consequently, equalities throughout~\eqref{eqn:ineqells} force
\begin{align}
    \label{eqn:index0}
    \ell(e_1)=-\ell(e_2)=1,\quad w_\ell(\tau)=2,\quad \ell(s)=C,
\end{align}
as claimed.

We turn to (1). Assume that no face in $\Phi_\ell$ is eligible.
For any $\tau\in \Phi_\ell$ such that $i_s(\tau)=0$, 
the new oriented top normal is \(m=e_1^\vee-e_2^\vee\) by \eqref{eqn:index0}. If $\ell(e_3)=0$, then $m=\ell\in\mathbf P_s$, contradicting the ineligibility condition~\eqref{eqn:failure}. Hence, $\ell(e_3)\ne0$. Let $j\in\{1,2\}$ such that $\ell(e_j)\ell(e_3)<0$. Since $A_3=0$, primitivity of $s$ and $C\geq 2$ imply that $A_1,A_2\ne 0$. Then $$
\Cone(e_j,e_3)\in\Phi_{\ell},\quad i_s(\Cone(e_j,e_3))\ne 0.
$$
Thus, there exists a $\tau'\in\Phi_\ell$ with $i_s(\tau')\ne 0$.

Now we choose a $\tau\in\Phi_\ell$ so that 
\begin{itemize}
   \item $i_s(\tau)\ne 0$.
    \item $\Lambda_s(\tau')$ is not strictly contained in $\Lambda_s(\tau)$, for any $\tau'\in\Phi_\ell$ with $i_s(\tau')\ne 0$.
    \item $i_s(\tau)\geq i_s(\tau')$, for every $\tau'\in \Phi_\ell$ with $i_s(\tau')\ne 0$ and $\Lambda_s(\tau')=\Lambda_s(\tau)$.
\end{itemize}
By assumption, $\tau$ is not eligible with respect to $C$ and $\ell.$ 
With notation as above, we have $A_1A_2\leq 0$. 

First we consider when $A_1A_2<0$. 
If $\ell(e_3)A_3= 0$, then $\ell(e_3)= 0$ since $i_s(\tau)=|A_3|\ne 0$. As above, we obtain a contradiction to~\eqref{eqn:failure}.
Thus, $\ell(e_3)A_3\ne 0$, and~\eqref{eqn:ineqells} implies that  \(A_3\ell(e_3)\) has sign opposite to \(A_1\).
  Lemma~\ref{lem-companion}
gives a \(\tau'\in \Phi_{\ell}\)  with $i_s(\tau')>0$ and 
\(\Lambda_s(\tau')\subsetneq\Lambda_s(\tau)\), contradicting the choice of $\tau$.

When $A_1A_2=0$,
without loss of generality, we may assume that 
\(A_1=0\) and \(A_2=\varepsilon C\), where \(\varepsilon=\pm1\).
It follows that $\mathrm{sgn}(A_3)=-\varepsilon$, since otherwise 
\(\varepsilon s\) lies in the relative interior of
\(\operatorname{Cone}(e_2,e_3)\), contradicting the assumption that
the ray $\bR_{\geq 0}(\varepsilon s)$ is in the fan. Therefore
\begin{align}\label{eqn:seqn}
      s=\varepsilon(Ce_2-|A_3|e_3),\qquad
   C\pi_s(e_2)=|A_3|\pi_s(e_3),
\end{align}
  and 
   \begin{align}\label{eqn:A3}
        |A_3|\ell(e_3)=C\ell(e_2)-\varepsilon \ell(s).
   \end{align}

If \(\ell(e_3)\ne0\), it follows from ~\eqref{eqn:A3} and \(C|\ell(e_2)|\ge C\geq \ell(s)\) that
\(\ell(e_3)\) has the same sign as \(\ell(e_2)\). Thus
\(\tau'=\operatorname{Cone}(e_1,e_3)\) is $\ell$-mixed. Primitivity of \(s\) gives \(\gcd(C,A_3)=1\), so 
\(0<|A_3|<C\). Then \eqref{eqn:seqn} implies that
\[
   \Lambda_s(\tau')=\Lambda_s(\tau),\qquad
   i_s(\tau')=C>|A_3|=i_s(\tau),
\]
contradicting the choice of $\tau$.

If \(\ell(e_3)=0\), then \(C\ell(e_2)=\varepsilon \ell(s)\), forcing \(\ell(s)=C\) and
\(\ell(e_2)=\varepsilon\). In particular, $\varepsilon=-1$. 
The old oriented top normal \(-e_2^\vee\) belongs
to \(\mathbf P_s\).
By convexity,
\[
   m=\varepsilon(e_2^\vee-e_1^\vee)
    =\left(1-\frac{1}{\ell(e_1)}\right)(- e_2^\vee)+\frac{1}{\ell(e_1)}\ell\in \mathbf P_s,
\]
again contradicting~\eqref{eqn:failure}.
\end{proof}

\begin{prop}\label{prop-termination}
Let $\Sigma_X,\Sigma_Y$ have cap $C=C_s(\Sigma_X,\Sigma_Y)\ge 2$.
Let $\ell$ be primitive, with either
$\ell\in\mathbf P_{s,\mathrm{prim}}$ or $0\leq\ell(s)<C$.
Then an iterated synchronized refinement of $\Sigma_X,\Sigma_Y$ choosing at each step an eligible face $\tau$ of maximal $w_{\ell}(\tau)$ terminates, with both resulting fans adapted to $\ell$. 
\end{prop}

\begin{proof}
If no $\ell$-mixed face remains, there is nothing to do. Otherwise, let 
$$
w_{\max}:=\max_{\tau\in \Phi_{\ell}} (w_{\ell}(\tau)).
$$
Let $\tau$ be a face with maximal $w_{\ell}(\tau)$ among all faces eligible with respect to $\ell$ and $C$.
By Lemma~\ref{lemm:if}, such a $\tau$ exists.
Put 
$$
c_j:=
 \sum_{\substack{\tau'\in\Sigma_X\cap\Phi_{\ell}\\  w_{\ell}(\tau')=j}}
 \bigl(1+U_{\Sigma_X,C}(\tau')\bigr) +
 \sum_{\substack{\tau'\in\Sigma_Y\cap \Phi_{\ell}\\  w_{\ell}(\tau')=j}}
 \bigl(1+U_{\Sigma_Y,C}(\tau')\bigr)\in \bZ_{\ge 0},
$$
and consider the tuple 
$$
{\bf c}=(c_j)_{w_{\max},w_{\max}-1,\ldots,2},
$$
ordered lexicographically, starting with its
highest-weight entry. 
Note that after a synchronized refinement
every new $\ell$-mixed 
face has weight strictly smaller than $w_{\max}$, by Lemma~\ref{lem-births}; thus, the length of the tuple is unchanged; we index tuples by the initial maximal length, and keep the zero entries. 
Let 
$$
{\bf c}^*={\bf c}^*(\tau)=(c_j^*)_{w_{\max},w_{\max}-1,\ldots,2}
$$
be the corresponding tuple after 
a synchronized refinement with center $\tau$; the sums are computed  
with respect to $\ell$-mixed faces in the new fans.

We show that 
\begin{align}
    \label{eqn:ineqc}
    {\mathbf c}^*<{\mathbf c}\quad (\text{in lexicographic order}).
\end{align}
By Lemma~\ref{lem-budget}, we know that $c_j^*>c_j$ only  if there is a 
new $\ell$-mixed face $\tau''$ with $w_{\ell}(\tau'')=j$. 
Let $w_{\mathrm{new}}$ be the maximal weight of a new $\ell$-mixed face; we set $w_{\mathrm{new}}=0$ if there are no new mixed faces.  

If $w_{\mathrm{new}}<w_\ell(\tau)$, then $c_j\geq c_j^*$
for all $j\geq w_\ell(\tau)$, and $c_{w_\ell(\tau)}>c_{w_\ell(\tau)}^*$, since the contribution from $\tau$ disappears. 
Thus~\eqref{eqn:ineqc} holds.

If $w_{\mathrm{new}}\geq w_\ell(\tau)$, then by Lemma~\ref{lem-births}, there is a $\tau'\in\Phi_\ell$ different from $\tau$ such that $\tau'$ has a changed coface, and 
$$
w_\ell(\tau')>w_{\mathrm{new}}\geq w_\ell(\tau)\geq 2.
$$
Since $\tau$ is an eligible face with maximal weight, $\tau'$ is not eligible. Then Lemma~\ref{lemm:if} implies that $i_s(\tau')\ne 0$, and Lemma~\ref{lem-budget} implies that the contribution from $\tau'$ to $c^*_{w_\ell(\tau')}$ decreases. Again, this implies \eqref{eqn:ineqc}.
\end{proof}

\begin{theo}\label{thm:mainsect4}
For $C\geq2$, there is a synchronized refinement preserving the
cap $C=C_s(\Sigma_X,\Sigma_Y)$ and keeping all oriented top normals in $\mathbf P_s$,
after which both resulting fans are adapted to every form 
$\ell\in \mathbf P_{s,\mathrm{prim}}$.
\end{theo}

\begin{proof}
Apply Proposition~\ref{prop-termination} successively to the
finitely many forms in $\mathbf P_{s,\mathrm{prim}}$. The
eligibility conditions preserve the bounds, and each completed
adaptation persists at later steps.
\end{proof}

\section{Matching cones with largest anchor height}
\label{sec-top}

Now we assume we are in the situation of Theorem~\ref{thm:mainsect4}: 
\begin{itemize}
    \item $|\Sigma_X|=|\Sigma_Y|$,
    \item  every top normal is in $\mathbf P_s$,
    \item supported signed anchor ray(s) are inserted,  by Lemma~\ref{lem-anchor}.
\end{itemize}
For $\ell\in\mathbf P_{s,\mathrm{prim}}$, let 
$
\Pi_\ell
$
be the plane in $N_{\bR}$ spanned by the lattice $\ker(\ell)$. 
The sublattice $N\cap \Pi_\ell$ is \emph{saturated}.
For a fan $\Sigma$ adapted to $\ell$, 
and $\sigma \in \Sigma$, the intersection $\sigma\cap \Pi_\ell$ is a face, which will be called {\em trace} of $\sigma$. The  
subfan
\[
\Sigma_{\ell}:=\{\sigma\in\Sigma:\sigma\subseteq\Pi_\ell\},
\]
is smooth in $N\cap\Pi_\ell$ and we have an equality of support
$
|\Sigma_{\ell}|=|\Sigma|\cap\Pi_\ell.
$

\begin{prop}\label{prop-top}
Let $\Sigma_X,\Sigma_Y$ be pure smooth $3$-dimensional fans with $|\Sigma_X|=|\Sigma_Y|$ and cap $C\geq 2$. There is a synchronized refinement
preserving the cap $C$ after which every maximal cone $\sigma$
with $C_s(\sigma)=C$, of either resulting fan, belongs to both resulting fans.
\end{prop}

Recall that  we are in the situation described at the beginning of
this section, and both fans are adapted to every $\ell\in\Pp$.

All further refinements in the proof of Proposition~\ref{prop-top} are obtained by applying
Proposition~\ref{prop-termination} to primitive forms $\ell'$ with $|\ell'(s)|<C$. These refinements
are synchronized, use only $2$-dimensional centers, and 
preserve the cap. They create no new
top plane, and every existing top plane persists. Consequently, the
assumptions listed at the beginning of this section hold at every stage,
and the set
\[
\cT\subseteq\Pp
\]
of oriented top normals of $\Sigma_X$ and $\Sigma_Y$  does
not change. Note that, for $\ell\in\Pp$, the plane $\Pi_\ell$ contains a
$2$-dimensional cone of $\Sigma_X\cup\Sigma_Y$ if and only if
$\ell\in\cT$.
We use two observations.

 \ 
 
\noindent
(a) Let $\ell\in\Pp$. An ordinary star subdivision with center
$\Cone(e_1,e_2)$ not contained in $\Pi_\ell$ does not change
$\Sigma_{X,\ell}$ and $\Sigma_{Y,\ell}$. Indeed, a cone contained in
$\Pi_\ell$ does not contain the center, and the new ray
$\bR_{\ge 0}(e_1+e_2)$ does not lie in $\Pi_\ell$: since the fans are adapted
to $\ell$, the values $\ell(e_1)$ and $\ell(e_2)$ are not of opposite signs,
and they are not both zero.

\ 

\smallskip
\noindent
(b) If a maximal cone $\sigma$ belongs to both fans at some stage
of a synchronized refinement, then at every later stage the maximal cones
contained in $\sigma$ are the same in the two fans. This is
Remark~\ref{rema:locality}.

\begin{proof}
We divide the proof into three steps.

\noindent
\emph{Step 1: matching the subfans in a top plane.} Fix $\ell\in\cT$.
By Proposition~\ref{lem-plane}, choose a complete centrally symmetric
smooth fan $\Delta$ in $N\cap \Pi_\ell$ containing the rays of both current
subfans $\Sigma_{X,\ell},\Sigma_{Y,\ell}$. Its restriction to the support $|\Sigma_{X,\ell}|=|\Sigma_{Y,\ell}|$ 
refines both $\Sigma_{X,\ell}$ and $\Sigma_{Y,\ell}$. For each
ray $\bR_{\geq 0}r\in \Delta(1)$, apply Proposition~\ref{prop-termination} to adapt both ambient  fans to a
primitive normal of $\operatorname{span}_{\bR}(s,r)$; this form vanishes on $s$. We call the resulting fans $\Sigma_X^*,\Sigma_Y^*$ respectively. 

Throughout these adaptations, every newly added ray on $\Pi_\ell$ is in $\Delta(1)$.
Indeed, by Observation (a) such a ray is $\bR_{\ge 0}(e_1+e_2)$, where the center
$\Cone(e_1,e_2)$ lies in $\Pi_\ell$ and is mixed with respect to a normal of
$\spanR(s,r)$, for some $\bR_{\ge 0}r\in\Delta(1)$. Since
$\ell(s)=C\neq 0$, this plane meets $\Pi_\ell$ in the line $\bR r$, which
therefore passes through the relative interior of $\Cone(e_1,e_2)$. As
$\Delta$ is centrally symmetric, one of the rays
$\bR_{\ge 0}(\pm r)\in\Delta(1)$ lies in the relative interior of
$\Cone(e_1,e_2)$, which implies that $\bR_{\ge 0}e_1$ and
$\bR_{\ge 0}e_2$ are rays of $\Delta$. Hence $\Delta$ induces a nontrivial
smooth subdivision of the smooth cone $\Cone(e_1,e_2)$, and this subdivision
contains the ray through $e_1+e_2$, by Proposition~\ref{lem-plane}.

Thus, every cone in $\Sigma_{X,\ell}^*\cup\Sigma_{Y,\ell}^*$ is a cone 
of $\Delta$, since its rays are rays of $\Delta$ and it is adapted to every line generated by a ray in $\Delta(1)$. It follows that $\Sigma_{X,\ell}^*=\Sigma_{Y,\ell}^*$ is the restriction of $\Delta$ to their common support. 
We record a consequence of the central symmetry of $\Delta$:

\

\noindent
(c) If $\bR_{\ge 0}e$ is a ray of
$\Sigma_{X,\ell}^*=\Sigma_{Y,\ell}^*$, then no $2$-dimensional cone of
this subfan has its two generators strictly on opposite sides of 
$\bR e$ in $\Pi_\ell$. Indeed, otherwise one of the rays $\bR_{\ge 0}(\pm e)$ of $\Delta$ would
lie in the relative interior of a cone of $\Delta$.

\

In Step~2 we continue to write $\Sigma_X^*,\Sigma_Y^*$ for the current
fans. We will see that the subfan $\Sigma_{X,\ell}^*=\Sigma_{Y,\ell}^*$
does not change during Step~2, so that (c) remains valid.

\smallskip
\noindent
\emph{Step 2: matching the cofaces of one cone.}
Let $\tau=\Cone(e_1,e_2)$ be a cone in $\Sigma^*_{X,\ell}=\Sigma^*_{Y,\ell}$. There is at most one coface of $\tau$ in each fan on one side of $\Pi_\ell$.
 Moreover, if a
coface $\Cone(e_1,e_2,e_3)$ occurs in one fan, there is a coface $\Cone(e_1,e_2,e_3')$ in the other fan on the same side of $\Pi_\ell$  since $|\Sigma_X^*|=|\Sigma_Y^*|$. Fix a side of $\Pi_\ell$ on which
such cofaces exist.

In the dual basis of $e_1,e_2,e_3$, we have
$e_3^\vee=\pm \ell$. Since $e_3$ and $e_3'$ are on the same side of $\Pi_\ell$, we have  $e_3^\vee(e'_3)=1$ by smoothness of the cones.
Hence
\[
 e'_3=b_1 e_1+b_2 e_2+e_3,\qquad b_1,b_2\in\bZ .
\]
Put $B_j=\max\{0,b_j\}$ and $\ell_j=e_j^\vee-B_j e_3^\vee$ for
$j=1,2$. 
One can check that if $b_j\leq 0$, then $\ell_j=e_j^\vee$ is the primitive normal of the two-dimensional face opposite \(e_j\) in $\Cone(e_1,e_2,e_3)$. If $b_j> 0$, then $\ell_j$ is the primitive normal of the two-dimensional face opposite \(e_j\) in $\Cone(e_1,e_2,e_3')$: it takes the value $1$ on $e_j$, and it
vanishes on the other generator of $\tau$ and on $e_3'$.
In particular, $|\ell_j(s)|\leq C$; if $|\ell_j(s)|=C$, then one of $\ell_j$,
$-\ell_j$ is an oriented top normal, and lies in $\Pp$.

We first treat $j=1$. Note that 
$$
\ell_1(e_1)=1,\quad \ell_1(e_2)=0,\quad \ell_1(e_3)=-B_1,\quad \ell_1(e_3')=b_1-B_1.
$$
In particular, $\ell_1(e_3)\le 0$ and $\ell_1(e_3')\le 0$.

If $|\ell_1(s)|=C$, then $\ell_1$ or $-\ell_1$ lies in $\Pp$ and every cone is $\ell_1$-adapted. Since $\ell_1(e_1)>0$,
this holds for $\Cone(e_1,e_3)$ and $\Cone(e_1,e_3')$ only if
$\ell_1(e_3)\ge 0$ and $\ell_1(e_3')\ge 0$. It follows that $b_1=0$. In this case, put
$e_3^*=e_3$ and $(e_3')^*=e_3'$.

If $|\ell_1(s)|<C$, apply
Proposition~\ref{prop-termination} with respect to $\ell_1$.
The subfans $\Sigma_{X,\ell}^*$ and $\Sigma_{Y,\ell}^*$ are unchanged since every cone in either subfan is $\ell_1$-adapted, and
remains so. Indeed, the restriction of $\ell_1$ to $\Pi_\ell$ vanishes
exactly on the line $\bR e_2$, so that by (c) no cone of the subfans
is $\ell_1$-mixed. Hence no center of the adaptation lies in $\Pi_\ell$
as long as the subfans are unchanged, and by (a) they are never changed.
In particular, $\tau$ remains a cone of both fans, with exactly one
coface on the chosen side in each of them.

We follow these two cofaces during the adaptation. Write the coface
in the first fan as $\Cone(e_1,e_2,g)$, with $g=e_3$ at the start. As
$\tau$ is never a center, this coface changes only by a star with center
$\Cone(e_1,g)$ or $\Cone(e_2,g)$. The second is never $\ell_1$-mixed,
since $\ell_1(e_2)=0$, and the first is $\ell_1$-mixed exactly when
$\ell_1(g)<0$. A star with center $\Cone(e_1,g)$ replaces
$\Cone(e_1,e_2,g)$ by $\Cone(e_1,e_2,e_1+g)$ and $\Cone(e_1+g,e_2,g)$, of
which only the first contains $\tau$; moreover
$\ell_1(e_1+g)=\ell_1(g)+1$. The same applies to the coface
$\Cone(e_1,e_2,g')$ in the second fan, with $g'=e_3'$ at the start.
When $b_1> 0$, $\Cone(e_1,e_3)$ is $\ell_1$-mixed and will be subdivided. After a synchronized refinement with center $\Cone(e_1,e_3)$, consider the new coface of $\Cone(e_1,e_2)$, $\Cone(e_1,e_2,e_1+e_3)$. We have 
\begin{align}
    \label{eqn:e31}
    e_3'=(b_1-1)e_1+b_2e_2+(e_1+e_3).
\end{align}
If $b_1<0$, then $\Cone(e_1,e_3')$ is $\ell_1$-mixed; after the star
with this center the new coface is $\Cone(e_1,e_2,e_1+e_3')$, and we have 
\begin{align}
    \label{eqn:e32}
(e_1+e_3')=(b_1+1)e_1+b_2e_2+e_3.
\end{align}
In both~\eqref{eqn:e31} and~\eqref{eqn:e32}, the coefficients of $e_1$ become closer to $0$. More precisely, $\ell_1(g)$ and $\ell_1(g')$ are $\le 0$ at the
start, and each of the stars above raises one of them by $1$, as long as
it is negative. Proposition~\ref{prop-termination} ends with both fans adapted to $\ell_1$;
as $\ell_1(e_1)>0$, this forces $\ell_1(g)\ge 0$ and $\ell_1(g')\ge 0$ at
the end. Hence both values are $0$ at the end. Thus, after applying Proposition~\ref{prop-termination} with respect to $\ell_1$, the cofaces in the two fans become 
$$
\Cone(e_1,e_2,e_3^*) \quad \text{and}\quad \Cone(e_1,e_2,(e_3')^*)
$$
where $e_3^*=e_3+B_1e_1$ and $(e_3')^*=e_3'+(B_1-b_1)e_1$, so that
\[
(e_3')^*=b_2e_2+e_3^*.
\]
This relation also holds in the case $|\ell_1(s)|=C$ treated above.
Similarly, after  applying Proposition~\ref{prop-termination} with respect to $\ell_2$ (if $|\ell_2(s)|<C$),  the coefficient of $e_2$ becomes 0 and the two cofaces coincide.
Here the argument for $j=1$ is applied to the new cofaces, with the
roles of $e_1$ and $e_2$ exchanged. In the dual basis of $e_1,e_2,e_3^*$
the forms $e_2^\vee$ and $e_3^\vee$ are the same as before, and so is the
coefficient $b_2$; thus $\ell_2$ is the same form as before. It is again
a primitive normal of a current two-dimensional face, so that
$|\ell_2(s)|\le C$. If $|\ell_2(s)|=C$, then $b_2=0$, as above.
Otherwise, the stars of the $\ell_2$-adaptation add multiples of $e_2$ to
the third generators of the two cofaces, so that the coefficient of $e_1$
remains $0$.

\smallskip
\noindent
\emph{Step 3: matching all cones and all top planes.}

Repeat Step~2 for all $2$-dimensional cones in $\Sigma_{X,\ell}^*$ and their cofaces on both sides of $\Pi_\ell$, and then carry out Steps~1 and 2 for each of the remaining $\ell\in\cT$. The set $\cT$ is finite and does not change. For a given $\ell$, the
subfan $\Sigma_{X,\ell}^*=\Sigma_{Y,\ell}^*$ does not change during
Step~2, so that there are finitely many pairs consisting of a cone $\tau$
and a side of $\Pi_\ell$, and each pair requires at most two applications
of Proposition~\ref{prop-termination}.
The process terminates.

It remains to check that cofaces which have been matched stay
matched. For $\ell\in\cT$, consider the property
\begin{itemize}
\item[$(\mathrm{M}_\ell)$] every maximal cone of either fan which has a
$2$-dimensional face in $\Pi_\ell$ belongs to both fans.
\end{itemize}

Step 2 matches the cofaces of each two-dimensional cone \(\tau\subset\Pi_\ell\) on each side where they occur. By Remark~\ref{rema:locality}, once matched, these cofaces are subdivided identically in both fans. Thus \((M_\ell)\) holds at the end of Step 2. It persists under later synchronized refinements: if a refined maximal cone \(\sigma'\subseteq\sigma\) has a two-dimensional face in \(\Pi_\ell\), then \(\sigma\cap\Pi_\ell\) contains that face and is itself a face of \(\sigma\) by adaptedness. Hence \(\sigma\) was already common by \((M_\ell)\), and Remark~\ref{rema:locality} gives the same subdivision of \(\sigma\) in both fans.

After this, every maximal cone in either fan which has a 2-dimensional face in $\Pi_\ell$ for some $\ell\in\mathbf P_{s,\mathrm{prim}}$ also belongs to the other fan. These are exactly the maximal cones $\sigma$ with $C_s(\sigma)=C$: such a cone has a two-dimensional face $\tau$ with
$i_s(\tau)=C$, and the oriented top normal of $\tau$ lies in $\cT$.  
\end{proof}

\section{Induction on the cap $C$}
\label{sec-unit}

Fix an anchor $s\in N$, and let $\Sigma_X$, $\Sigma_Y$ be {\em pure} smooth 3-dimensional fans in $N$.
The proof of Oda's conjecture in dimension 3 (Theorem~\ref{thm-mainoda} and Theorem~\ref{thm-fan}) proceeds by induction on the 
cap $C=C_s(\Sigma_X,\Sigma_Y)$. 
 
\subsection*{Base case}
Here, we handle the base case, when $C=1$. Put
$$
\bar{N}:=N/\bZ s, \quad \bar{M}:=\Hom(\bar{N},\bZ),
$$
consider the projection
$$
\pi_s:N_\bR\to\bar N_\bR=N_\bR/\bR s,
$$
and let 
\(\bar e=\pi_s(e)\), for $e\in N$. For \(\tau=\Cone(e_1,e_2)\in\Sigma_X\cup\Sigma_Y\), we have 
\begin{align}
    \label{eqn:bare1}
      i_s(\tau)=|{\det}_N(s,e_1,e_2)|
           =|{\det}_{\bar N}(\bar e_1,\bar e_2)|\in\{0,1\}.
\end{align}
Thus, for each primitive generator $e$ of a ray, $\bar e$ is either $0$ or
primitive.
We start with a version of Proposition~\ref{prop-termination}, in the case $C=1$.
\begin{lemm}\label{lemm-waladaption}
Let \(\Sigma_X,\Sigma_Y\) have cap $C=C_s(\Sigma_X,\Sigma_Y)=1$. Fix
a nonzero \(\ell\in M\) with
\(|\ell(s)|\le1\). Then:
\begin{enumerate}
     \item If there exists an $\ell$-mixed face, then an $\ell$-mixed face $\tau$ of
greatest weight $w_\ell(\tau)$ among all $\ell$-mixed faces admits a synchronized refinement
preserving the cap $C$. 
\item An iterated synchronized refinement of $\Sigma_X,\Sigma_Y$ choosing at each step such a face $\tau$ as in (1) terminates, with both resulting fans adapted to $\ell$. 
\end{enumerate}
\end{lemm}

\begin{proof}
Let 
\(\tau=\Cone(e_1,e_2)\) be an $\ell$-mixed face of greatest $w_{\ell}(\tau)=w_{\max}$ among $\ell$-mixed faces. Assume that  $\ell(e_1)>0>\ell(e_2)$. In any coface \(\Cone(e_1,e_2,e_3)\) in either fan, write
\[
 s=A_1 e_1+A_2 e_2+A_3 e_3,\quad |A_i|\in\{0,1\}, i=1,2,3.
\]
If a synchronized refinement with center $\tau$ increases the cap, then we have \(A_1=-A_2=\varepsilon\in\{1,-1\}\), and
\begin{align}
    \label{eqn:le3max}
 |A_3\,\ell(e_3)|=|\ell(s)-\varepsilon w_{\max}|\geq w_{\max}-1\geq 1,
\end{align}
since $|\ell(s)|\leq 1$ and $w_{\max}\geq 2$. Thus,  if $i_s(\tau)=|A_3|=0$, then a synchronized refinement with center $\tau$ preserves the cap, and $\tau$ satisfies the conditions in (1). 

When $i_s(\tau)\ne 0$ for every $\ell$-mixed face with $w_\ell(\tau)=w_{\max}$, we choose $\tau=\Cone(e_1,e_2)$ so that 
\begin{itemize}
    \item $w_{\ell}(\tau)=w_{\max}$ ,
    \item $\Lambda_s(\tau')$ is not strictly contained in $\Lambda_s(\tau)$ for every $\tau'\in\Phi_\ell$ such that $w_\ell(\tau')=w_{\max}$, with $\Lambda_s(\tau),\Lambda_s(\tau')$ defined as in~\eqref{eqn:lambda}.
\end{itemize}
If a synchronized refinement with center $\tau$ increases the cap, then 
$$
\bar e_3=-\varepsilon A_3(\bar e_1-\bar e_2).
$$
\begin{itemize} 
\item If \(\ell(e_3)<0\), put $\tau'=\Cone(e_1,e_3)$,
$\Lambda_s(\tau')=\Cone(\bar e_1,\bar e_1-\bar e_2)$.
\item 
If \(\ell(e_3)>0\), put $\tau'=\Cone(e_3,e_2)$, 
$\Lambda_s(\tau')=\Cone(\bar e_1-\bar e_2,-\bar e_2)$.
\end{itemize}
In both cases, $\tau'\in \Phi_\ell$, $\Lambda_s(\tau')\subsetneq\Lambda_s(\tau)$, and~\eqref{eqn:le3max} implies that 
$$
w_\ell(\tau')\geq |\ell(e_3)|+1\ge w_{\max},
$$
contradicting the choice of
\(\tau\). Thus, $\tau$ satisfies conditions in (1). 

For (2), it suffices to show that after subdividing $\tau$, 
any new $\ell$-mixed face $\tau'$  satisfies 
$$
w_\ell(\tau')<w_{\max}.
$$
Indeed, this holds for $\tau'=\Cone(e_1,e_1+e_2)$ or $\Cone(e_1+e_2,e_2)$, since $\ell(e_1)>0>\ell(e_2)$.
Assume that $\tau'=\Cone(e_1+e_2,e_3)$ is $\ell$-mixed. 
\begin{itemize} 
\item 
If \(\ell(e_1+e_2)>0\), then 
$\Cone(e_1,e_3)$ is $\ell$-mixed and 
$$
w_{\max}\geq w_\ell(\Cone(e_1,e_3))=|\ell(e_1)|+|\ell(e_3)|>w_\ell(\tau').
$$
\item 
If \(\ell(e_1+e_2)<0\), then 
$\Cone(e_2,e_3)$ is $\ell$-mixed and we have 
$$
w_{\max}\geq w_\ell(\Cone(e_2,e_3))>w_\ell(\tau').
$$
\end{itemize}
\end{proof}

\begin{lemm}\label{lem:quotient}
After a  synchronized refinement  $\Sigma_X^*,\Sigma_Y^*$ of $\Sigma_X, \Sigma_Y$ preserving the cap $C$, there is a
complete centrally symmetric smooth fan \(\bar\Sigma\) in \(\bar N\)
such that for every $\sigma \in \Sigma_X^*\cup \Sigma_Y^*$, one has $\pi_s(\sigma)\in \bar\Sigma$.  
\end{lemm}

\begin{proof}
By Lemma~\ref{lem-anchor}, we may assume that every supported ray generated by \(s\) or \(-s\) is a ray of both $\Sigma_X,\Sigma_Y$.
Let \(\bar\Sigma\) be a complete centrally symmetric smooth fan in $\bar N$ containing images of every ray in $\Sigma_X\cup\Sigma_Y$, as in Proposition~\ref{lem-plane}.

We repeat the following process for every line  spanned by a ray of \(\bar\Sigma\): let $\ell=\bar\ell\circ\pi_s\in M$ where the line is given by  $\ker(\bar\ell )$ for $\bar\ell\in\bar M$, and apply
Lemma~\ref{lemm-waladaption} with respect to $\ell$. 
We show that the image of each cone in the resulting fans is a cone in $\bar\Sigma$.

Since the resulting fans are adapted to every $\ell$ as above, it suffices to show that the image of every new nonzero projected ray under $\pi_s$
is a ray of \(\bar\Sigma\). We proceed by induction. Let \(\tau=\operatorname{Cone}(e_1,e_2)\) be an $\ell$-mixed center of a synchronized refinement in this process. Since $\ell(e_1)>0>\ell(e_2)$, we know that $\bar e_1, \bar e_2\ne 0$. It follows that $\bar\tau=\Cone(\bar e_1,\bar e_2)$ is a 2-dimensional cone in $\bar N_\bR$, since otherwise one of  $s$ and $-s$ lies in the relative interior of \(\tau\). Then~\eqref{eqn:bare1} implies that $\bar \tau$ is smooth, and a ray in \(\bar\Sigma\) is in the interior of $\bar\tau$. Thus \(\bar\Sigma\) induces a nontrivial smooth subdivision of $\bar\tau$. By Proposition~\ref{lem-plane}, \(\Cone(\bar e_1+\bar e_2)\in\bar\Sigma\), which is the image of the new ray $e_1+e_2$.
\end{proof}

\subsection*{The sides of the strip.}

Let $\Sigma_X$ and $\Sigma_Y$ be the resulting fans after synchronized refinements and
$\bar\Sigma$ the corresponding 2-dimensional fan as in Lemma~\ref{lem:quotient}.
For $\bar\tau=\Cone(\bar e_1,\bar e_2)\in\bar\Sigma(2)$ in $\pi_s(|\Sigma_X|)$, we take the strip 
$$
\mathcal S_{\bar\tau}:=\pi_s^{-1}([\bar e_1,\bar e_2]),
$$
where $[\bar e_1,\bar e_2]$ is the line segment connecting $\bar e_1$ and $\bar e_2$. The fans $\Sigma_X$ and $\Sigma_Y$ give rise to two subdivisions of $\mathcal S_{\bar\tau}\cap|\Sigma_X|$ given by its intersection with each cone in the fan. 
 For every cone $\sigma\in \Sigma_X\cup\Sigma_Y$ meeting $\mathcal S_{\bar\tau}$, we know by Lemma~\ref{lem:quotient} that $\sigma'=\sigma \cap\pi_s^{-1}(\bar\tau)$ is a face of $\sigma$ such that 
$$|\sigma|\cap \mathcal S_{\bar\tau}=|\sigma'|\cap \mathcal S_{\bar\tau},
$$
and $\pi_s(\sigma')$ is either $\bar\tau$, or one of the ray generators of $\bar\tau$. Thus, a subdivision of $\mathcal S_{\bar\tau}\cap|\Sigma_X|$ by one of the fans
is given by the cones $\sigma'$ in that fan such that $\pi_s(\sigma')$ is either $\bar\tau$, or one of the ray generators of $\bar\tau$. We have the following possibilities for such $\sigma'$:
\begin{itemize}
    \item $\sigma'$ is a ray projecting to $\Cone(\bar e_1)$ or $\Cone(\bar e_2)$: it gives a vertex on one of the lines $\pi_s^{-1}(\bar e_1)$ or $\pi_s^{-1}(\bar e_2)$,
    \item $\sigma'$ is a 2-dimensional cone not containing $s$ or $-s$: it cuts out an edge with two vertices on the lines $\pi_s^{-1}(\bar e_1)$ or $\pi_s^{-1}(\bar e_2)$. When the vertices lie on the same line, the smoothness of the cone implies that the edge has lattice length $1$.
    \item $\sigma'$ is a 3-dimensional cone not containing $s$ or $-s$: it cuts out a triangle with three vertices on  the lines $\pi_s^{-1}(\bar e_1)$ and $\pi_s^{-1}(\bar e_2)$, where the side on the lines has length $|s|$.
    \item $\sigma'$ is a cone containing $s$ or $-s$: it cuts out an unbounded region, with vertices on the two lines. 
\end{itemize}

 Our goal is to match the subdivisions of the strip $\mathcal S_{\bar{\tau}}$ induced by $\Sigma_X,\Sigma_Y$. Note that on the line $\pi_s^{-1}(\bar e_1)$, an unbounded edge comes from $\Cone(e_1,s)$ or $\Cone(e_1,-s)$, for some $e_1\in N$ such that $\pi_s(e_1)=\bar e_1$.
A star subdivision with center $\Cone(e_1,s)$ (respectively, $\Cone(e_1,-s)$) preserves the cap and changes the vertex of the unbounded edge from $e_1$ to $e_1+s$ (resp. $e_1-s$). Thus,  by iterated synchronized refinements, the vertices of unbounded edges on lines $\pi_s^{-1}(\bar e_1), $ and $\pi_s^{-1}(\bar e_2)$ agree for the subdivisions given by the two fans. Since the fans have same support and the length of each bounded edge on the lines is $|s|$, the bounded edges on both sides of $\mathcal S_{\bar\tau}$ also agree.

\begin{lemm}\label{lemm:matchstrip}
Assume that the subdivisions on the side $\pi_s^{-1}(\bar e)$ agree for every $\bar e\in\bar\Sigma(1)$. Fix $\tau\in\bar\Sigma(2)$ in $\pi_s(|\Sigma_X|)$. After an iterated synchronized refinement of $\Sigma_X$, $\Sigma_Y$ preserving the cap $C=1$, the subdivisions of \(\mathcal S_{\bar\tau}\)
given by the two obtained fans agree, and the subdivision of \(\mathcal S_{\bar\tau'}\) for any other supported $\tau'\in\bar \Sigma(2)$ is unchanged.
\end{lemm}

\begin{proof}
As explained, we may assume that the subdivisions, in particular, the edges and vertices on two sides of $\mathcal S_{\bar\tau}$, agree. Since $|\Sigma_X|=|\Sigma_Y|$, the unbounded cells in the two subdivisions, if present, also agree. 

List all lattice points between the highest and lowest (oriented with respect to the direction of $s$) vertices on each side of $\mathcal S_{\bar\tau}$ as
\[
 R_i=R_0+is\quad (0\le i\le k_1),
 \qquad S_j=S_0+js\quad (0\le j\le k_2),
\]
including points outside the support. 
For each pair \((i,j)\),
the {\em grid plane} \(H_{ij}=\operatorname{span}_{\R}(R_i,S_j)\) cuts
the strip along the line segment \([R_i,S_j]\). Let  \(h_{ij}\in M\) be the normal of $H_{ij}$ such that 
\begin{align}
    \label{eqn:hnormal}
     h_{ij}(s)=1,\qquad h_{ij}(R_0)=-i,\qquad h_{ij}(S_0)=-j.
\end{align}
Note that $h_{ij}$ is integral
because \(s,R_0,S_0\) form a lattice basis.

Apply Lemma~\ref{lemm-waladaption} successively to each
\(\ell=h_{ij}\) in the subfans generated by maximal cones $\sigma$ such that 
\(\pi_s(\sigma)\subseteq\bar\tau\) is 2-dimensional. This induces a synchronized refinement of $\Sigma_X$, $\Sigma_Y$, since every cone over the boundary rays of $\bar\tau$ or other supported $\bar{\tau}'\in \bar\Sigma(2)$ is unchanged. Indeed, a 2-dimensional cone over a boundary ray of $\bar\tau$ is not $h_{ij}$-mixed for any $h_{ij}$ and will not be subdivided throughout. Similarly, the subdivisions on the two sides of $\mathcal S_{\bar \tau}$ are unchanged, and subdivisions of  other strips $\mathcal S_{\bar \tau'}$ are unchanged. It remains to show that the two subdivisions inside $\mathcal S_{\bar \tau}$ agree after the synchronized refinements.
We show separately that the vertices and edges agree.

\emph{Vertices.} First, we show that every 2-dimensional cone in the fans with 2-dimensional image under $\pi_s$
lies in a grid plane, at any step of the synchronized refinement given by Lemma~\ref{lemm-waladaption}. This holds for cones in $\Sigma_X$ and $\Sigma_Y$.
We argue by induction. 

Assume the assertion holds before a step of the synchronized refinement with center $\Cone(e_1,e_2)$. Let $\ell$ be the current
form to which we apply Lemma~\ref{lemm-waladaption}. Assume that
$
 \ell(e_1)>0>\ell(e_2),$ and let $ f=e_1+e_2.
$
By the induction hypothesis, there is a grid plane $\ker(h)$ such that $h(e_1)=h(e_2)=0$. For each coface
$\operatorname{Cone}(e_1,e_2,e_3)$, the only new 2-dimensional cone after the subdivision which does not lie in $\ker(h)$ is
$\operatorname{Cone}(f,e_3)$. It suffices to show that when $\pi_s(\Cone(f,e_3))$ is 2-dimensional, $\operatorname{Cone}(f,e_3)$ is contained in a grid plane.

Write $s=A_1e_1+A_2e_2+A_3e_3$. 
Since $|\det(s,e_1,e_2)|=1$, we have $|A_3|=1$. 
By the cap $C=1$ and the choice of center in Lemma~\ref{lemm-waladaption}, 
\[
  |A_1|\leq1,\qquad |A_2|\leq1,\qquad |A_1-A_2|\leq1.
\]
If $\bar e_3=0$, then $\Cone(e_1,e_2,e_3)$ is unbounded on $S_{\bar\tau}$ and
thus is $\ell$-adapted, which is a contradiction. It follows that $\bar e_3\in\{\bar e_1,\bar e_2,\bar f\}$.
If $\bar e_3=\bar f$, then $\pi_s(\Cone(f,e_3))$ is 1-dimensional.

If $\bar e_3=\bar e_1$, then $e_3=e_1\pm s$. The choice $e_1+s$
would make $\operatorname{Cone}(e_3,e_2)$ $\ell$-mixed with $$w_\ell(\Cone(e_3,e_2))=\ell(e_1)-\ell(e_2)+1>w_\ell(\Cone(e_1,e_2)),$$
contrary to the weight maximality in the choice of centers in Lemma~\ref{lemm-waladaption}. Thus $e_3=e_1-s$. Similarly, if
$\bar e_3=\bar e_2$, then $e_3=e_2+s$.
Since $|\det(s,e_1,e_2)|=1$, there is a unique
$h'\in M$ satisfying
\[
  h'(s)=1,\qquad h'(e_1)=1,\qquad h'(e_2)=-1.
\]
Then $\operatorname{Cone}(f,e_3)\subseteq\ker(h')$,
because
\[
  h'(f)=h'(e_1-s)=h'(e_2+s)=0.
\]
It remains to show that $h'$ is a normal of a grid plane. Write the primitive
 generator of a boundary of $\bar\tau$ as $x\bar e_1+y\bar e_2$.
Since 
$\bar e_1,\bar e_2\in\bar\tau$ are linearly independent, $xy\leq 0$. Assume that $R_0$ lies above $x\bar e_1+y\bar e_2$. 
Then 
$$
(h'-h)(R_0)=x-y,\quad (\ell-h)(R_0)=\ell(e_1)x+\ell(e_2)y.
$$
The first
value lies between zero and the second. It follows that $h'(R_0)$ lies between $h(R_0)$ and
$\ell(R_0)$, and likewise for $S_0$. Since $h$ and $\ell$ are normals of grid planes, we have 
\[
  -k_1\leq h'(R_0)\leq0,\qquad -k_2\leq h'(S_0)\leq0.
\]
By~\eqref{eqn:hnormal}, $h'$ is also a normal of a grid plane. 

We show that the vertices agree.
Note that every new vertex is the intersection of two grid planes in $\mathcal S_{\bar\tau}$. Indeed, $h$ and $h'$ as above satisfy
\[
  h(f)= h'(f)=0,
\]
and $\ker(h)\cap\ker(h')$ is 
the line through $f$. Note that $h'$ can be defined similarly when $\bar e_3=\bar f$. 
Conversely, for any intersection  $p\in [R_{i_1},S_{j_1}]\cap [R_{i_2},S_{j_2}]$ of grid planes in $\mathcal S_{\bar\tau}$ in the support of the fans, $p$ is a vertex in both subdivisions of $\mathcal S_{\bar\tau}$ since every cone is adapted to $H_{i_1,j_1}$ and $H_{i_2,j_2}$ after applying Lemma~\ref{lemm-waladaption}.
Since the vertices on the two sides already
agree, we conclude that vertices of both subdivisions agree.

\smallskip
\noindent\emph{Edges.}
Every edge not parallel to $s$ in the subdivisions arises from a 2-dimensional cone whose image under $\pi_s$ is 2-dimensional and which lies on a grid plane, as is proved above. 
It follows that the interior of two different edges in the two subdivisions is disjoint, after applying Lemma~\ref{lemm-waladaption}.

Every bounded 2-dimensional component of the subdivision of $\mathcal S_{\bar\tau}$ is a triangle, since it comes from a 3-dimensional cone. Let $E$ be an edge in the subdivision given by $\Sigma_X$. 
Recall that unbounded cells are already matched. 
If $E$ is not in an unbounded cell, then   $E$ is contained in a triangle in the subdivision by $\Sigma_Y$. Since the vertices of subdivisions agree, $E$ is a side of the triangle and also an edge in the subdivision by $\Sigma_Y$. Thus, the edges of the two subdivisions also agree. 
\end{proof}

\begin{theo}\label{thm:unit}
Let \(\Sigma_X,\Sigma_Y\) be pure smooth three-dimensional fans
with the same support and cap \(C=C_s(\Sigma_X,\Sigma_Y)=1\)
at an anchor \(s\). They admit a synchronized
refinement ending in a common smooth fan. Every intermediate fan
has cap one at \(s\).
\end{theo}

\begin{proof}
Apply Lemma~\ref{lemm:matchstrip} to each $\tau\in\bar\Sigma(2)$ in $\pi_s(|\Sigma_X|)$ iteratively. The cap is preserved.
The subdivisions of each strip $\mathcal S_{\bar\tau}$ given by the resulting two fans agree, and the resulting fans are identical.  
\end{proof}

\subsection*{Main result} We now prove Oda's conjecture in dimension 3.
\begin{theo}[Oda's conjecture in dimension 3]\label{thm-fan}
Assume $\rank(N)=3$ and let $\Sigma_X,\Sigma_Y$ be smooth fans in $N_\bR$,
with $|\Sigma_X|=|\Sigma_Y|$.  Then there is a smooth fan $\Sigma_Z$ in $N_{\bR}$ obtainable from
both $\Sigma_X,\Sigma_Y$
by ordinary star subdivisions.
For pure 3-dimensional fans the refinements can be synchronized.
\end{theo}
\begin{proof}
    We first prove the assertion for {\em pure} fans $\Sigma_X$ and $\Sigma_Y$, by induction on the  cap
$C=C_s(\Sigma_X,\Sigma_Y)$ for an anchor $s$. When $C=1$, the assertion follows from Theorem~\ref{thm:unit}.
When $C>1$, apply Proposition~\ref{prop-top} and denote the resulting fans by $\Sigma_X^*$ and $\Sigma_Y^*$. Let
$\Sigma_{X,Y}$ be the common subfan generated by the maximal cones
of anchor height $C$ in $\Sigma_X^*$ and $\Sigma_Y^*$.
Let $\Sigma_X'$ and $\Sigma_Y'$ be subfans generated by
remaining maximal cones in  $\Sigma_X^*$ and $\Sigma_Y^*$ respectively. We have $|\Sigma_X'|=|\Sigma_Y'|$ and both are pure fans with cap at most $C-1$. By the induction hypothesis, there exists a synchronized refinement of $\Sigma_X'$ and $\Sigma_Y'$ ending in a common smooth fan. Applying the synchronized refinement to $\Sigma_X^*$ and $\Sigma_Y^*$ with the same center at each step, we obtain the desired fan $\Sigma_Z$, since the induced synchronized refinement induces identical subdivisions of $\Sigma_{X,Y}$ by Remark~\ref{rema:locality}.

Now we prove the assertion when at least one of $\Sigma_X$ and $\Sigma_Y$ is not pure. 
Let $\Sigma_X'$ and $\Sigma_Y'$ be the subfans generated by 3-dimensional cones in $\Sigma_X$ and $\Sigma_Y$ respectively. Then $|\Sigma_X'|=|\Sigma_Y'|$ and both are pure fans. By the proof above, there is a synchronized refinement of $\Sigma_X$ and $\Sigma_Y$ where the subfans generated by 3-dimensional cones in the resulting fans $\Sigma_X^*$ and $\Sigma_Y^*$ agree, and no center of subdivisions is a 2-dimensional cone not contained in any 3-dimensional cone.

For each $\tau\in \Sigma_X^*(2)\cup\Sigma_Y^*(2)$
not contained in any 3-dimensional cone in either $\Sigma_X^*$ or $\Sigma_Y^*$, let $\Pi_{\tau}$ be the plane spanned by $\tau$.
Let $\Sigma_{X,\tau}$ and $\Sigma_{Y,\tau}$ 
be the subfans generated by those 
$\tau'\in \Sigma_{X}^*(2)\cup \Sigma_{Y}^*(2)$ contained in $\Pi_{\tau}$
and not contained in any 3-dimensional cone in either $\Sigma_X^*$ or $\Sigma_Y^*$. 
We know $|\Sigma_{X,\tau}|=|\Sigma_{Y,\tau}|$.
By Proposition~\ref{lem-plane}, there exists a smooth planar fan in $\Pi$ obtained from both $\Sigma_{X,\tau}$ and $\Sigma_{Y,\tau}$ by ordinary star subdivisions. 
We extend the subdivisions to $\Sigma_X^*$ and $\Sigma_Y^*$, which do not change any 3-dimensional cones, by Remark~\ref{rema:locality}. Repeating this process for every plane containing a maximal 2-dimensional cone in $\Sigma_X^*$ or $\Sigma_Y^*$, all 2-dimensional and 3-dimensional cones in the resulting fans agree, and thus the resulting fans agree. 
\end{proof}

\bibliographystyle{alpha}
\bibliography{strong-factorization}

\begin{thebibliography}{AKMW02}

\bibitem[AKMW02]{AKMW}
D.~Abramovich, K.~Karu, K.~Matsuki, and J.~W{\l}odarczyk.
\newblock Torification and factorization of birational maps.
\newblock {\em J. Amer. Math. Soc.}, 15(3):531--572, 2002.

\bibitem[AMR99]{abramovichstrong}
D.~Abramovich, K.~Matsuki, and S.~Rashid.
\newblock A note on the factorization theorem of toric birational maps after
  {M}orelli and its toroidal extension.
\newblock {\em Tohoku Math. J. (2)}, 51(4):489--537, 1999.

\bibitem[AP26]{adiprasito-pak}
K.~A. Adiprasito and I.~Pak.
\newblock All triangulations have a common stellar subdivision.
\newblock {\em Invent. Math.}, 245:1117--1137, 2026.

\bibitem[Bak26]{Bakhtary}
P.~Bakhtary.
\newblock Sharp bounds and canonical blow-ups for toric projectivization, 2026.
\newblock {\tt arXiv:2605.25013}.

\bibitem[CLS11]{toriccox}
D.~A. Cox, J.~B. Little, and H.~K. Schenck.
\newblock {\em Toric Varieties}, volume 124 of {\em Graduate Studies in
  Mathematics}.
\newblock American Mathematical Society, Providence, RI, 2011.

\bibitem[CS07]{Cutlocal}
S.~D. Cutkosky and H.~Srinivasan.
\newblock Factorizations of birational extensions of local rings.
\newblock {\em Illinois J. Math.}, 51(1):41--56, 2007.

\bibitem[Cut04a]{cutkosky-strong}
S.~D. Cutkosky.
\newblock Strong toroidalization of birational morphisms of 3-folds, 2004.
\newblock {\tt math/0412497}.

\bibitem[Cut04b]{cutkosky-toroidalization}
S.~D. Cutkosky.
\newblock Toroidalization of birational morphisms of 3-folds, 2004.
\newblock {\tt arXiv:0407258}.

\bibitem[Cut07]{Cut-memoirs}
S.~D. Cutkosky.
\newblock Toroidalization of dominant morphisms of 3-folds.
\newblock {\em Mem. Amer. Math. Soc.}, 190(890):vi+222, 2007.

\bibitem[DCG18]{deconcini}
C.~De~Concini and G.~Gaiffi.
\newblock Projective wonderful models for toric arrangements.
\newblock {\em Adv. Math.}, 327:390--409, 2018.

\bibitem[DSK11]{da-silva-karu}
S.~Da~Silva and K.~Karu.
\newblock On {O}da's strong factorization conjecture.
\newblock {\em Tohoku Math. J. (2)}, 63(2):163--182, 2011.

\bibitem[Kar05]{karulocal}
K.~Karu.
\newblock Local strong factorization of toric birational maps.
\newblock {\em J. Algebraic Geom.}, 14(1):165--175, 2005.

\bibitem[Mat00]{Matsukierra}
K.~Matsuki.
\newblock Correction: ``{A} note on the factorization theorem of toric
  birational maps after {M}orelli and its toroidal extension'' [{T}ohoku
  {M}ath.\ {J}.\ (2) {\bf 51} (1999), no.\ 4, 489--537; {MR}1725624
  (2000i:14073)] by {D}. {A}bramovich, {M}atsuki and {S}. {R}ashid.
\newblock {\em Tohoku Math. J. (2)}, 52(4):629--631, 2000.

\bibitem[Oda78]{oda-1978}
T.~Oda.
\newblock {\em Lectures on Torus Embeddings and Applications}, volume~58 of
  {\em Tata Institute of Fundamental Research Lectures on Mathematics and
  Physics}.
\newblock Tata Institute of Fundamental Research and Springer-Verlag, Bombay
  and Berlin, 1978.
\newblock Based on joint work with Katsuya Miyake.

\end{thebibliography}
\end{document}